\documentclass[12pt,a4paper]{amsart}

\usepackage{amsmath,amssymb}
\usepackage{enumerate}
\usepackage[margin=2.5cm]{geometry}
\usepackage{hyperref}

\newtheorem{theorem}{Theorem}[section]
\newtheorem{lemma}[theorem]{Lemma}
\newtheorem{proposition}[theorem]{Proposition}
\newtheorem{corollary}[theorem]{Corollary}

\theoremstyle{definition}
\newtheorem{definition}[theorem]{Definition}
\newtheorem{example}[theorem]{Example}
\newtheorem{remark}[theorem]{Remark}

\title[Two-generated Huneke--Wiegand ideals]{Two-generated Huneke--Wiegand ideals:\\ effective criteria and structural restrictions}

\author{Pedro~A.~Garc\'{\i}a-S\'{a}nchez}
\address{{P.A.}~Garc\'{\i}a-S\'{a}nchez\\ Departamento de \'Algebra, Universidad de Granada, E-18071 Granada, Spain. ORCID: \href{https://orcid.org/0000-0003-2330-9871}{0000-0003-2330-9871}.}
\email{pedro@ugr.es}

\author{Raheleh Jafari}
\address{R.~Jafari\\ Mosaheb Institute of Mathematics, Kharazmi University, 50 Taleghani Avenue, 15618-36314 Tehran, Iran. ORCID: \href{https://orcid.org/0000-0002-9877-6928}{0000-0002-9877-6928}.}
\email{rjafari@khu.ac.ir}

\author{Ignacio Ojeda}
\address{I.~Ojeda\\ Departamento de Matem\'aticas, Universidad de Extremadura, 06071 Badajoz, Spain. ORCID: \href{https://orcid.org/0000-0003-3173-5934}{0000-0003-3173-5934}.}
\email{ojedamc@unex.es}



\begin{document}

\begin{abstract}
We characterize the Huneke--Wiegand property for two-generated relative ideals of numerical semigroups using Ap\'ery data and the minimal generators of an auxiliary numerical semigroup. This yields an explicit finite criterion and a formula for the length of tensor torsion. For irreducible numerical semigroups, we obtain structural restrictions on every failure of the property, including divisibility, size, and extremal-generator conditions. In particular, failures can occur only at non-complete-intersection leaves of the tree of irreducible numerical semigroups with fixed Frobenius number. In Kunz coordinates, the torsion length is affine on finitely many rational polyhedral regions, with a uniform formulation at fixed multiplicity. As a further application, we prove that every symmetric numerical
semigroup of multiplicity at most nine is Huneke--Wiegand. Examples illustrate the criterion, recover Pham's counterexample, and construct infinitely many non-Huneke--Wiegand pairs of fixed multiplicity by gluing.
\end{abstract}

\maketitle

\section{Introduction}

Let $S$ be a numerical semigroup and let $I$ be a non-principal relative ideal of $S$. Relative ideals of $S$ correspond to monomial fractional ideals
of the numerical semigroup ring $\Bbbk[t^S]$.
For non-principal relative ideals, the Huneke--Wiegand property
is equivalent to the existence of nonzero torsion in the tensor
product of the corresponding fractional ideal with its dual
\cite[Theorem~6]{GL}. In the two-generated case, translation and normalization reduce the problem to relative ideals of the form
\[
I=\{0,x\}+S,\qquad x\in\mathbb N\setminus S.
\]
We call the difference $x$ between the two minimal generators the
\emph{shift} of the ideal.

Our aim is to give an effective characterization of the
Huneke--Wiegand property for these ideals and to relate
it to the structure of the ambient numerical semigroup.

The original Huneke--Wiegand conjecture predicted that a finitely generated torsion-free module over a one-dimensional Gorenstein local domain must be free whenever its tensor product with its dual is torsion-free. Pham recently constructed a two-generated monomial counterexample over a symmetric numerical semigroup ring \cite{Pham}; see also \cite{CGI}. This counterexample shifts the focus from establishing the property in full generality to understanding when and why it holds or fails. Symmetric numerical semigroups correspond to the Gorenstein case, while irreducible numerical semigroups provide the natural semigroup-theoretic setting considered below.

Several sufficient conditions are already known for the Huneke-Wiegand property to hold on an ideal of a numerical semigroup. If $\mu_S$ denotes the number of minimal relative-ideal generators, the strict inequality
\begin{equation}\label{generator-count-criterion}
\mu_S(I)\mu_S(I^*)>\mu_S(I+I^*)
\end{equation}
implies the Huneke--Wiegand property. Herzinger \cite[Main Theorem]{H-1996} proves this inequality for numerical semigroups of multiplicity at most seven, and Herzinger--Sanford \cite[Theorem~2.33]{HS-2004} prove it in multiplicity eight for arbitrary non-principal relative ideals. Consequently, every relative ideal of a numerical semigroup of multiplicity at most eight is Huneke--Wiegand. One of the applications of our results is to extend this multiplicity bound to nine in the symmetric case, without any restriction on the number of generators of the relative ideal. Equality in the generator count does not, however, imply vanishing of torsion; see \cite[p.~3067]{H-1996} and Example~\ref{equal-counts-example}. Other positive cases include two-generated ideals in complete intersection numerical semigroups \cite[Corollary~22]{GL} and the symmetric generalized arithmetic-sequence families considered in \cite{LOPPRW}.

Our starting point is the arithmetic-sequence criterion of \cite[Remark~15]{GL}. For $I=\{0,x\}+S$, put $I^*=S-I$ and $I^*_0=I^*\cup\{0\}$. The latter is a numerical semigroup, and the criterion can be rewritten as
\[
I\text{ is Huneke--Wiegand}\text{ if and only if }\bigl(\operatorname{msg}(I^*_0)+2x\bigr)\cap S\neq\emptyset.
\]
This formulation is particularly useful because the additive minimal generators of $I^*_0$ need not coincide with the minimal generators of $I^*$ as a relative ideal.

We describe these generators using Ap\'ery data. Put $m=\operatorname{m}(S)$ and consider the Ap\'ery set
$\operatorname{Ap}(S,m)=\{w_0,\ldots,w_{m-1}\}$,
where $w_i$ is the smallest element of $S$ congruent
to $i$ modulo $m$. Set 
\[
\alpha_i=\max\{w_i,w_{i+x}-x\},\qquad \beta_k=\min_{i+j\equiv k\;(\mathrm{mod}\,m)}(\alpha_i+\alpha_j), 
\] 
and 
\[
\gamma_k=\max\{w_k,w_{k+x}-x,w_{k+2x}-2x\}. 
\]
The numbers $\alpha_i$, $\beta_k$, and $\gamma_k$ are the residue-class thresholds for $I^*$, $I^*+I^*$, and $D_x=\{a\in\mathbb Z:a,a+x,a+2x\in S\}$, respectively. Theorem~\ref{effective-characterization} gives the effective characterization
\[
I\text{ is Huneke--Wiegand}\text{ if and only if }\beta_k>\gamma_k\text{ for some }k.
\]
Equivalently, the property fails precisely when $D_x=I^*+I^*$, or when $\beta_k=\gamma_k$ for every residue class. Using \cite[Proposition~4.3]{L}, Proposition~\ref{torsion-length} shows that these thresholds determine the length of the tensor torsion:
\[
\lambda(S,x)=\frac1m\sum_{k=0}^{m-1}(\beta_k-\gamma_k).
\]
Thus a single finite computation both decides the Huneke--Wiegand property and measures the torsion when it is nonzero.

For irreducible numerical semigroups, Frobenius duality yields additional structural information. We prove several sufficient conditions for the Huneke--Wiegand property and show that every failure must satisfy strong restrictions. In particular, if $F$ is the Frobenius number of an irreducible numerical semigroup  and $I=\{0,x\}+S$ is not Huneke--Wiegand, then
\[
x\leq F/2-\operatorname{m}(S),\qquad F-x,F-2x\in S\setminus\operatorname{msg}(S),\qquad \max\operatorname{msg}(I^*_0)=F-2x.
\]
There is also a divisibility obstruction determined by the minimal generators of $S$. Moreover, Corollary~\ref{leaf} shows that every two-generated relative ideal is Huneke--Wiegand whenever $S$ is not a leaf of the Blanco--Rosales tree of irreducible numerical semigroups with fixed Frobenius number. Combining these results with the known complete intersection case, Theorem~\ref{reduction-theorem} shows that every possible failure over an irreducible semigroup occurs at a non-complete-intersection leaf and satisfies the preceding size, divisibility, and extremal-generator conditions.

The threshold description is also compatible with the polyhedral descriptions of numerical semigroups with fixed multiplicity and Frobenius number in \cite{BOR} and of normalized relative ideals of a fixed numerical semigroup in \cite[Theorem~4.4]{CDG}. For fixed multiplicity, Frobenius number, and shift, Proposition~\ref{polyhedral-characterization} shows that the Huneke--Wiegand and non-Huneke--Wiegand loci are finite unions of sets of integer points of rational polyhedra and that the torsion length is affine on each region. The Frobenius and genus equalities reduce the number of independent Kunz coordinates, and the resulting regions can be tested as integer linear feasibility problems.

The final section illustrates the scope of the criteria. Example~\ref{equal-counts-example} shows that the exact criterion can detect torsion when the sufficient generator-count test \eqref{generator-count-criterion} is inconclusive, while Proposition~\ref{pham-certificate} gives an explicit certificate for Pham's counterexample. We also combine the divisibility obstruction with the gluing equivalence of \cite[Proposition~10]{GL}. This produces the infinite family of Corollary~\ref{fixed-multiplicity-family}, showing that multiplicity $112$ admits infinitely many normalized non-Huneke--Wiegand pairs. Finally, Theorem~\ref{symmetric-multiplicity-nine} proves that every two-generated relative ideal of a symmetric numerical semigroup of
multiplicity nine is Huneke--Wiegand. As a consequence,
Corollary~\ref{symmetric-multiplicity-at-most-nine} establishes that
every symmetric numerical semigroup of multiplicity at most nine
is Huneke--Wiegand.

%%%%%%%%%%%%%%%%%%%%%%%%%%%%%%%%%%%%%%%%%%%%%%%%%%%%%%%%%%%%%%%%%%%%%%
%%%%%%%%%%%%%%%%%%%%%%%%%%%%%%%%%%%%%%%%%%%%%%%%%%%%%%%%%%%%%%%%%%%%%%
\section{Preliminaries}\label{sec:preliminaries}

We write $\mathbb{N}=\{0,1,2,\ldots\}$. Throughout, $S$ denotes a numerical semigroup with minimal generating set $\operatorname{msg}(S)=\{m_1,\ldots,m_e\}$, where $m_1<\cdots<m_e$. We denote by $\operatorname{F}(S)$ the Frobenius number of $S$, that is, the largest integer not belonging to $S$; in particular, $\operatorname{F}(\mathbb N)=-1$. The multiplicity of $S$, denoted by $\operatorname{m}(S)$, is the smallest positive integer belonging to $S$.

\begin{definition}
A relative ideal of $S$ is a nonempty set $I\subseteq\mathbb{Z}$ such that $I+S\subseteq I$ and $s+I\subseteq S$ for some $s\in\mathbb{Z}$. We say that $I$ is normalized if $\min(I)=0$. If $I$ and $J$ are relative ideals of $S$, we write $J-I=\{z\in\mathbb{Z}:z+I\subseteq J\}$, which is again a relative ideal of $S$. In particular, the dual of a relative ideal $I$ with respect to $S$ is 
\[
I^*:=S-I=\{z\in\mathbb{Z}:z+I\subseteq S\}.
\]
\end{definition}

If $I$ and $J$ are relative ideals of $S$, then so are $I\cup J$, $I\cap J$, and
\[
I+J=\{i+j:i\in I,\ j\in J\}.
\] 

For $x\in\mathbb{Z}$, the principal relative ideal of $S$ generated by $x$ is $x+S=\{x+s:s\in S\}$. If $X=\{x_1,\ldots,x_n\}\subseteq\mathbb{Z},\ n \geq 1$, the relative ideal of $S$ finitely generated by $X$ is $X+S=\bigcup_{i=1}^n(x_i+S)$.

A finite set $X\subseteq I$ is a generating set of a relative ideal $I$ if $I=X+S$. The relative ideal $I$ has a unique minimal generating set, consisting of those $a\in I$ for which $a-s\notin I$ for every $s\in S\setminus\{0\}$, that is, the set $\operatorname{Minimals}_{\le_S}(I)$, where $\le_S$ is the order induced by $S$: $a\le_S b$ if $b-a\in S$. For a quick introduction to numerical semigroup ideals, please refer to \cite[Chapter~3]{ns-app}.

We denote the cardinality of $\operatorname{Minimals}_{\le_S}(I)$ by $\mu_S(I)$. For a numerical semigroup $T$, the notation $\operatorname{msg}(T)$ refers instead to its minimal generators as an additive monoid, namely its nonzero elements which are not sums of two nonzero elements of $T$.

We next recall the definition of the Huneke--Wiegand property for
relative ideals from \cite{GL}.

\begin{definition}\label{def}
A relative ideal $I$ of $S$ is called Huneke--Wiegand if it is
principal or if there exist relative ideals $P$ and $Q$ such that
\begin{enumerate}[(a)]
\item $I=P\cup Q$;
\item $(P+I^*)\cap(Q+I^*)\neq(P\cap Q)+I^*$.
\end{enumerate}
We say that $S$ is a Huneke--Wiegand numerical semigroup if every
relative ideal of $S$ is Huneke--Wiegand.
\end{definition}

\begin{lemma}[{\cite[Remark~4]{GL}}]\label{translationHW}
Let $I$ be a relative ideal of $S$ and let $t\in\mathbb{Z}$. Then
$I$ is Huneke--Wiegand if and only if $I+t$ is Huneke--Wiegand.
\end{lemma}

\begin{proof}
One has $(I+t)^*=I^*-t$. Translating a decomposition $I=P\cup Q$
by $t$ leaves both sides of Definition~\ref{def}(b) unchanged.
\end{proof}

In particular, when studying the Huneke--Wiegand property, we may always replace a relative ideal by its normalization. Let $J$ be a normalized non-principal relative ideal of $S$, and write its minimal generating set as $J=\{0,x_1,\ldots,x_r\}+S$. The condition $0\in J$ forces $x_1,\ldots,x_r\in\mathbb N\setminus S$ and $J^*\subseteq S$. Thus,
\[
J^*=\{a\in S:a+x_i\in S\text{ for all }i=1,\ldots,r\}.
\]
Notice that $J^*$ is closed under addition. Moreover, every integer $a>\operatorname{F}(S)$ belongs to $J^*$, because $a+x_i>\operatorname{F}(S)$ for every $i$, whereas $\operatorname{F}(S)\notin J^*$ since $J^*\subseteq S$. Therefore $J^*_0:=J^*\cup\{0\}$ is a numerical semigroup with $\operatorname{F}(J^*_0)=\operatorname{F}(S)$.

We now specialize to the two-generated case. After relabeling the generators if necessary, every normalized non-principal two-generated relative ideal has the form $I=\{0,x\}+S$, with $x\in\mathbb N\setminus S$. For such an ideal, $I^*=\{a\in S:a+x\in S\}$, and the preceding construction gives the numerical semigroup $I^*_0=I^*\cup\{0\}$.

The arithmetic-sequence criterion of \cite[Remark~15]{GL} admits the following equivalent formulations.

\begin{proposition}\label{minGenCriterion}
Let $S$ be a numerical semigroup, and let $I=\{0,x\}+S$ with $x\in\mathbb N\setminus S$. The following are equivalent:
\begin{enumerate}[(i)]
\item $I$ is Huneke--Wiegand;
\item there exists $a\in S\setminus(I^*+I^*)$ such that $\{a+x,a+2x\}\subseteq S$;
\item there exists $a\in\operatorname{msg}(I^*_0)$ such that $a+2x\in S$.
\end{enumerate}
\end{proposition}

\begin{proof}
By \cite[Remark~15]{GL}, $I$ is Huneke--Wiegand if and only if there is an irreducible arithmetic sequence $(a,a+x,a+2x)$ in $S$. Such a sequence decomposes into two one-step sequences exactly when $a=b+c$ for some $b,c\in I^*$. This proves the equivalence of (i) and (ii).

Since $x\notin S$, one has $0\notin I^*$. Thus the nonzero elements of $I^*_0$ are precisely the elements of $I^*$, and hence $\operatorname{msg}(I^*_0)=I^*\setminus(I^*+I^*)$. The equivalence of (ii) and (iii) follows from this identity and the fact that $a\in I^*$ if and only if $a,a+x\in S$.
\end{proof}

In particular, if there exists $a\in\operatorname{msg}(I^*_0)$ with $a>\operatorname{F}(S)-2x$, then $I$ is Huneke--Wiegand, since $a+2x>\operatorname{F}(S)$ and hence $a+2x\in S$. Thus, we obtain the following corollary.

\begin{corollary}\label{cor:max-gen-non-HW}
Let $I=\{0,x\}+S$, with $x\in\mathbb{N}\setminus S$. If $I$ is not Huneke--Wiegand, then $\max(\operatorname{msg}(I^*_0))\le \operatorname{F}(S)-2x$.    
\end{corollary}

%%%%%%%%%%%%%%%%%%%%%%%%%%%%%%%%%%%%%%%%%%%%%%%%%%%%%%%%%%%%%%%%%%%%%%
%%%%%%%%%%%%%%%%%%%%%%%%%%%%%%%%%%%%%%%%%%%%%%%%%%%%%%%%%%%%%%%%%%%%%%
\section{An effective Ap\'ery characterization}\label{sec:apery}

Throughout this section, $S$ denotes a numerical semigroup with multiplicity $m=\operatorname{m}(S)$ and Frobenius number $F=\operatorname{F}(S)$. We first describe the Apéry data of $J^*$ and use it to determine the minimal generators of the numerical semigroup $J^*_0$ associated with a normalized non-principal relative ideal $J$. We then specialize to two-generated ideals and combine this description with Proposition~\ref{minGenCriterion} to obtain an effective Huneke--Wiegand criterion.

%%%%%%%%%%%%%%%%%%%%%%%%%%%%%%%%%%%%%%%%%%%%%%%%%%%%%%%%%%%%%%%%%%%%%%
\subsection{An Ap\'ery description of \texorpdfstring{$J^*_0$}{J-star-zero}}

For a relative ideal $A$ of $S$, its Ap\'ery set with
respect to $m$ is
\[
\operatorname{Ap}(A,m)=\{a\in A:a-m\notin A\}.
\]
It consists of the least element of $A$ in each residue
class modulo $m$.

Recall that the Ap\'ery set of $S$ with respect to $m$ is $\operatorname{Ap}(S,m)=\{w_0,\ldots,w_{m-1}\}$, where $w_i$ is the least element of $S$ congruent to $i$ modulo $m$. Ap\'ery sets of relative ideals and their behavior under ideal operations are studied in \cite[Section~4]{CDG}; in particular, intersections are described by coordinatewise maxima and sums by a min--plus rule, see \cite[Remark~4.1 and Proposition~4.8]{CDG}. We apply this point of view to the dual of a relative ideal. Throughout the paper, subscripts of the Ap\'ery elements $w_i$ are read modulo $m$: for every $t\in\mathbb Z$, we write $w_t=w_k$, where $0\leq k<m$ and $t\equiv k\pmod m$.

Let $J=\{0,x_1,\ldots,x_r\}+S$ be a normalized non-principal relative ideal of $S$, and set $x_0=0$. We may assume that $\{x_0,\dots,x_r\}=\operatorname{Minimals}_{\le_S}(J)$; in particular, $x_j\notin S$ for $j\geq1$. Recall that the dual of $J$ is
\[
J^*=\{a\in S:a+x_j\in S\text{ for all }j=1,\ldots,r\}.
\]
Thus $J^*$ is obtained by imposing simultaneously a finite collection of membership conditions in $S$.

For each residue class modulo $m$, the least element of $J^*$ in that class is given by the following threshold. For $i\in\{0,\ldots,m-1\}$, set
\begin{equation}\label{alpha-apery-general}
\alpha_i(J)=\max_{0\leq j\leq r}\{w_{i+x_j}-x_j\}.
\end{equation}
If $i+x_j=\ell m+k$ with $0\leq k<m$, then $w_{i+x_j}-x_j=w_k-x_j\equiv i\pmod m$.

The formula in \cite[Theorem~46]{CDG-reflexive} expresses
$\operatorname{Ap}(I-J,m)$ in terms of $\operatorname{Ap}(I,m)$
and $\operatorname{Ap}(J,m)$. Here we compute $\operatorname{Ap}(J^*,m)$
from $\operatorname{Ap}(S,m)$ and $\operatorname{Minimals}_{\le_S}(J)$.

\begin{lemma}\label{Istar-apery-general}
One has $\operatorname{Ap}(J^*,m) =\{\alpha_0(J),\ldots,\alpha_{m-1}(J)\}$.
Moreover, for every $i\in\{0,\ldots,m-1\}$, one has
\[
J^*\cap(i+m\mathbb Z)=\alpha_i(J)+m\mathbb N.
\]
\end{lemma}

\begin{proof}
Let $z\equiv i\pmod m$. For every $j\in\{0,\ldots,r\}$, the integer $z+x_j$ is congruent to $i+x_j$ modulo $m$. Hence $z+x_j\in S$ if and only if $z+x_j\geq w_{i+x_j}$, or equivalently $z\geq w_{i+x_j}-x_j$. Since $z\in J^*$ if and only if $z+x_j\in S$ for every $j=0,\ldots,r$, it follows that $z\in J^*$ if and only if $z\geq\alpha_i(J)$. The result follows because $\alpha_i(J)\equiv i\pmod m$.
\end{proof}

We next determine the threshold vector of $J^*+J^*$ using the min--plus rule for Apéry data. For each $k\in\{0,\ldots,m-1\}$, set
\begin{equation}\label{beta-apery-general}
\beta_k(J)=\min\{\alpha_i(J)+\alpha_j(J):0\leq i,j<m,\ i+j\equiv k\pmod m\}.
\end{equation}

\begin{lemma}\label{Istar-sum-apery-general}
For every $k\in\{0,\ldots,m-1\}$, one has $(J^*+J^*)\cap(k+m\mathbb Z)=\beta_k(J)+m\mathbb N$.
\end{lemma}

\begin{proof}
The min--plus rule of \cite[Proposition~4.8]{CDG} extends from normalized ideals to arbitrary relative ideals by translation and relabeling of the residue classes. Applying this rule gives
\[
\operatorname{Ap}(J^*+J^*,m)
=\{\beta_0(J),\ldots,\beta_{m-1}(J)\}.
\]
The assertion follows from the definition of the Ap\'ery set.
\end{proof}

The comparison between $\alpha_k(J)$ and $\beta_k(J)$ will therefore determine precisely which elements of $J^*$ are minimal generators of $J^*_0$.

As observed in Section~\ref{sec:preliminaries}, $J^*_0:=J^*\cup\{0\}$ is a numerical semigroup with the same Frobenius number as $S$. Since its nonzero elements are precisely those of $J^*$, one has $\operatorname{msg}(J^*_0)=J^*\setminus(J^*+J^*)$.

\begin{proposition}\label{msg-Istar-apery}
Let $S$ be a numerical semigroup and let $J$ be a non-principal relative ideal of $S$ minimally generated by $\{0,x_1,\dots,x_s\}$. For every $k\in\{0,\ldots,m-1\}$, one has
\[
\operatorname{msg}(J^*_0)\cap(k+m\mathbb Z)
=
\{\alpha_k(J)+\ell m:\ell\in\mathbb N,\ \alpha_k(J)+\ell m<\beta_k(J)\},
\]
where $\alpha_k$ and $\beta_k$ are defined as in \eqref{alpha-apery-general} and \eqref{beta-apery-general}.
\end{proposition}

\begin{proof}
By Lemmas~\ref{Istar-apery-general} and~\ref{Istar-sum-apery-general}, the elements of $J^*$ congruent to $k$ modulo $m$ form $\alpha_k(J)+m\mathbb N$, whereas the elements of $J^*+J^*$ in the same residue class form $\beta_k(J)+m\mathbb N$. Since $J^*+J^*\subseteq J^*$, one has $\beta_k(J)\geq\alpha_k(J)$. The assertion follows from $\operatorname{msg}(J^*_0)=J^*\setminus(J^*+J^*)$.
\end{proof}

The preceding construction applies to normalized non-principal relative ideals with any finite number of generators. We now specialize to the two-generated case $I=\{0,x\}+S$, where $x\in\mathbb N\setminus S$. In this case, the thresholds for $I^*$ and $I^*+I^*$ are
\[
\alpha_i=\alpha_i(I)=\max\{w_i,w_{i+x}-x\}
\]
\begin{equation}\label{eq:beta-two-gens}
\beta_k=\beta_k(I)=\min\{\alpha_i+\alpha_j:0\leq i,j<m,\ i+j\equiv k\pmod m\}.
\end{equation}
By Proposition~\ref{msg-Istar-apery}, for every $k\in\{0,\ldots,m-1\}$ one has
\[
\operatorname{msg}(I^*_0)\cap(k+m\mathbb Z)=\{\alpha_k+\ell m:\ell\in\mathbb N,\ \alpha_k+\ell m<\beta_k\}.
\]
In particular, if $\alpha_k<\beta_k$, then the largest minimal generator of $I^*_0$ congruent to $k$ modulo $m$ is $\beta_k-m$. We now combine this description with Proposition~\ref{minGenCriterion} to obtain an effective Huneke--Wiegand criterion.

%%%%%%%%%%%%%%%%%%%%%%%%%%%%%%%%%%%%%%%%%%%%%%%%%%%%%%%%%%%%%%%%%%%%%%
\subsection{The effective criterion and the torsion length}

Put $D_x=\{a\in\mathbb Z:a,a+x,a+2x\in S\}$. Equivalently,
\[
D_x=(\{0,x,2x\}+S)^*=S\cap(-x+S)\cap(-2x+S).
\]
The coordinatewise-maximum rule used in~\eqref{alpha-apery-general} shows that the least element of $D_x$ congruent to $k$ modulo $m$ is
\begin{equation}\label{eq:gamma-two-gens}
\gamma_k=\max\{w_k,w_{k+x}-x,w_{k+2x}-2x\}.
\end{equation}
Thus $\operatorname{Ap}(D_x,m)=\{\gamma_0,\ldots,\gamma_{m-1}\}$ and, for every $k\in\{0,\ldots,m-1\}$,
\begin{equation}\label{Dx-apery}
D_x\cap(k+m\mathbb Z)=\gamma_k+m\mathbb N.
\end{equation}

Moreover, $I^*+I^*\subseteq D_x$. Indeed, if $b,c\in I^*$, then $b,c,b+x,c+x\in S$, and therefore $b+c$, $b+c+x$, and $b+c+2x$ belong to $S$.

\begin{theorem}\label{effective-characterization}
Let $S$ be a numerical semigroup with multiplicity $m$, and let
$I=\{0,x\}+S$ with $x\in\mathbb N\setminus S$. Write
$\operatorname{Ap}(S,m)=\{w_0=0,w_1,\ldots,w_{m-1}\}$ and let
$\beta_k$ and $\gamma_k$ be as in \eqref{eq:beta-two-gens}
and \eqref{eq:gamma-two-gens}. The following are equivalent:
\begin{enumerate}[(i)]
\item $I$ is Huneke--Wiegand;
\item $D_x\setminus(I^*+I^*)\neq\emptyset$;
\item $\beta_k>\gamma_k$ for some $k\in\{0,\ldots,m-1\}$;
\item for some $k\in\{0,\ldots,m-1\}$, one has $\alpha_k<\beta_k$ and $\beta_k-m+2x\geq w_{k+2x}$.
\end{enumerate}
\end{theorem}

\begin{proof}
By Proposition~\ref{minGenCriterion}, $I$ is Huneke--Wiegand if and only if $D_x\setminus(I^*+I^*)$ is nonempty.

By~\eqref{Dx-apery} and Lemma~\ref{Istar-sum-apery-general}, specialized to $J=I$, the thresholds of $D_x$ and $I^*+I^*$ in residue class $k$ are $\gamma_k$ and $\beta_k$, respectively. Since $I^*+I^*\subseteq D_x$, one has $\beta_k\geq\gamma_k$. Thus the difference is nonempty in residue class $k$ exactly when $\beta_k>\gamma_k$.

Finally, $\gamma_k=\max\{\alpha_k,w_{k+2x}-2x\}$. Hence $\beta_k>\gamma_k$ is equivalent to $\alpha_k<\beta_k$ and $\beta_k>w_{k+2x}-2x$. Since $\beta_k$ and $w_{k+2x}-2x$ are congruent modulo $m$, the latter strict inequality is equivalent to $\beta_k-m+2x\geq w_{k+2x}$. This proves the equivalence of (iii) and (iv).
\end{proof}

We next use the same comparison to measure the torsion. Let $\Bbbk$ be a field, put $A=\Bbbk[t^S]$ and $\mathfrak a=(1,t^x)A$, and define
\[
\lambda(S,x)
=
\ell_A\bigl(\mathrm T(\mathfrak a\otimes_A\operatorname{Hom}_A(\mathfrak a,A))\bigr),
\]
where $\mathrm T$ denotes the torsion submodule.

\begin{proposition}\label{torsion-length}
Let $S$ be a numerical semigroup and let $x\in \mathbb{N}\setminus S$. Then
\begin{equation}\label{torsion-length-apery}
\lambda(S,x)=\frac1m\sum_{k=0}^{m-1}(\beta_k-\gamma_k),
\end{equation}
where $\beta_k$ and $\gamma_k$ are defined as in \eqref{eq:beta-two-gens} and \eqref{eq:gamma-two-gens}. Moreover, each $(\beta_k-\gamma_k)/m$ is a nonnegative integer. In particular, $\lambda(S,x)=0$ if and only if $\beta_k=\gamma_k$ for every $k$.
\end{proposition}

\begin{proof}
By \cite[Proposition~4.3]{L}, applied to the ideals corresponding to $I$ and $I^*$, the torsion length is given by the defect between $D_x$ and $I^*+I^*$. Under the monomial correspondence used in Theorem~\ref{effective-characterization}, this defect is $D_x\setminus(I^*+I^*)$. Hence $\lambda(S,x)=|D_x\setminus(I^*+I^*)|$. The thresholds of these two sets are $\gamma_k$ and $\beta_k$, respectively. Hence, in the residue class $k$ modulo $m$, the difference $D_x\setminus(I^*+I^*)$ contains exactly $(\beta_k-\gamma_k)/m$ elements. Summing over all residue classes gives
\eqref{torsion-length-apery}. Since $\beta_k\geq\gamma_k$ and $\beta_k\equiv\gamma_k\equiv k\pmod m$, each $(\beta_k-\gamma_k)/m$ is a nonnegative integer, and the last assertion follows.
\end{proof}

Thus $I$ is Huneke--Wiegand if and only if $\lambda(S,x)>0$, while
\[
\lambda(S,x)=0
\quad\Longleftrightarrow\quad
D_x=I^*+I^*
\quad\Longleftrightarrow\quad
\beta_k=\gamma_k\text{ for every }k.
\]
Formula~\eqref{torsion-length-apery} is independent of the field $\Bbbk$. It also remains valid after localization at the homogeneous maximal ideal, since the torsion module has finite length and is supported there.

\begin{example}
Let $S=\langle3,4\rangle$ and $I=\{0,1\}+S$. The thresholds are
\[
\begin{array}{c|rrr}
k&0&1&2\\ \hline
w_k&0&4&8\\
\alpha_k&3&7&8\\
\beta_k&6&10&11\\
\gamma_k&6&7&8
\end{array}
\]
Thus $I^*_0=\langle3,7,8\rangle$ and $D_1\setminus(I^*+I^*)=\{7,8\}$. Hence $I$ is Huneke--Wiegand and $\lambda(S,1)=2$. The two irreducible arithmetic sequences are $(7,8,9)$ and $(8,9,10)$.
\begin{verbatim}
    gap> s:=NumericalSemigroup(3,4);;
    gap> i:=[0,1]+s;;
    gap> AperyList(i);
    [ 0, 1, 5 ]
    gap> iv:=s-i;;
    gap> AperyList(iv);
    [ 3, 7, 8 ]
    gap> AperyList(iv+iv);
    [ 6, 10, 11 ]
    gap> dx:=Intersection(0+s,iv,s-([0,2]+s));;
    gap> AperyList(dx);
    [ 6, 7, 8 ]
\end{verbatim}

\end{example}

Once the Ap\'ery vector of $S$ and the shift $x$ are known, computing the $\alpha_k$ and $\gamma_k$ requires $O(m)$ arithmetic operations, while computing all the $\beta_k$ requires $O(m^2)$ operations.

%%%%%%%%%%%%%%%%%%%%%%%%%%%%%%%%%%%%%%%%%%%%%%%%%%%%%%%%%%%%%%%%%%%%%%
%%%%%%%%%%%%%%%%%%%%%%%%%%%%%%%%%%%%%%%%%%%%%%%%%%%%%%%%%%%%%%%%%%%%%%
\section{Structural criteria for irreducible semigroups}

We now apply Proposition~\ref{minGenCriterion} to irreducible numerical semigroups other than $\mathbb N$. Recall that a numerical semigroup is said to be irreducible if it cannot be expressed as the intersection of two other numerical semigroups properly containing it. This family is the union of the set of symmetric and pseudo-symmetric numerical semigroups (see \cite[Chapter~3]{GR}). Our aim is to derive necessary conditions for a two-generated relative ideal to be non-Huneke--Wiegand.

The case $S=\mathbb{N}$ is excluded because all its relative ideals are principal. We shall use the following form of Frobenius duality. If $S$ is irreducible with Frobenius number $F$, then $z\in S$ if and only if $F-z\notin S$ and $z\neq F/2$. This follows from the usual symmetric and pseudo-symmetric characterizations of irreducible numerical semigroups; see \cite[Proposition~4.4]{GR}.

We first record a multiplicity obstruction that will be used in the final reduction theorem.

\begin{proposition}\label{known-multiplicity-bound}
If $\operatorname{m}(S)\leq 8$, then every relative ideal of $S$ is Huneke--Wiegand.
\end{proposition}

\begin{proof}
Principal relative ideals are Huneke--Wiegand by Definition~\ref{def}.
Let $I$ be non-principal. If $\operatorname{m}(S)=8$, then
\cite[Theorem~2.33]{HS-2004} gives \eqref{generator-count-criterion},
so $I$ is Huneke--Wiegand.

Suppose that $\operatorname{m}(S)\leq7$. By Lemma~\ref{translationHW},
we may translate $I$ so that $I\subseteq S$. Let $\mathfrak a$ be the
corresponding monomial ideal of $A=\Bbbk[t^S]$, and let $\mathfrak m$
be the homogeneous maximal ideal of $A$. The minimal monomial
generators of $\mathfrak a$ remain minimal after localization at
$\mathfrak m$. The local ring $A_{\mathfrak m}$ has multiplicity
$\operatorname{m}(S)$ and normalization $\Bbbk[t]_{(t)}$ with the same
residue field. The Main Theorem of \cite{H-1996} therefore gives
nonzero torsion in the localization at $\mathfrak m$ of
$\mathfrak a\otimes_A\operatorname{Hom}_A(\mathfrak a,A)$.
Since torsion commutes with localization, this tensor product has
nonzero torsion. By \cite[Theorem~6]{GL}, $I$ is Huneke--Wiegand.
\end{proof}

\begin{proposition}\label{irreducible-reflected-criterion}
Let $S$ be an irreducible numerical semigroup with Frobenius number $F$, and let $I=\{0,x\}+S$ with $x\in\mathbb{N}\setminus S$. Then $I$ is Huneke--Wiegand if and only if there exists $a\in\operatorname{msg}(I^*_0)$ such that $F-a-2x\notin S$ and $a+2x\neq F/2$.
\end{proposition}

\begin{proof}
By Proposition~\ref{minGenCriterion}, $I$ is Huneke--Wiegand if and only if there exists $a\in\operatorname{msg}(I^*_0)$ such that $a+2x\in S$. Applying Frobenius duality to $z=a+2x$, this is equivalent to $F-a-2x\notin S$ and $a+2x\neq F/2$.
\end{proof}

Recall that the set of pseudo-Frobenius numbers of $S$ is \[ \operatorname{PF}(S)=\{z\in\mathbb{Z}\setminus S:z+s\in S \text{ for every }s\in S\setminus\{0\}\}. \] For an irreducible numerical semigroup, one has $\operatorname{PF}(S)=\{F\}$ in the symmetric case and $\operatorname{PF}(S)=\{F/2,F\}$ in the pseudo-symmetric case (see \cite[Chapter~4]{GR}).

\begin{lemma}\label{F/2,F/4}
Let $S$ be an irreducible numerical semigroup with Frobenius number $F$, and let $I=\{0,x\}+S$ with $x\in\mathbb{N}\setminus S$. If $x\in\{F,F/2,F/4\}$, then $I$ is Huneke--Wiegand.
\end{lemma}

\begin{proof}
If $x=F$, then $I^*_0=S$ and every minimal generator $a$ satisfies $a+2x>F$. Otherwise, $2x$ is either $F$ or $F/2$, and in each case $2x$ is a pseudo-Frobenius number of $S$. Hence $a+2x\in S$ for every $a\in\operatorname{msg}(I^*_0)\subseteq S\setminus\{0\}$, and Proposition~\ref{minGenCriterion} applies.
\end{proof}

Let $\operatorname{msg}(S)=\{m_1,\ldots,m_e\}$. For each $j\in\{1,\ldots,e\}$, set $g_j=\gcd(\operatorname{msg}(S)\setminus\{m_j\})$, and put
\[
d(S):=\operatorname{lcm}(g_1,\ldots,g_e).
\]
The following proposition extends the divisibility obstruction in \cite[Lemma~2.1]{LOPPRW} from symmetric to irreducible numerical semigroups.

\begin{proposition}\label{divisibility-obstruction}
Let $S$ be an irreducible numerical semigroup with Frobenius number $F$, and let $I=\{0,x\}+S$, where $x\in\mathbb{N}\setminus S$. If $g_j\nmid x$ for some $j\in\{1,\ldots,e\}$, then $I$ is Huneke--Wiegand.
\end{proposition}

\begin{proof}
Fix $j$ and set $a=F-x+m_j$. We first show that $a\in S$. If $x\neq F/2$, Frobenius duality gives $F-x\in S$, and hence $a\in S$. If $x=F/2$, then $S$ is pseudo-symmetric and $F/2\in\operatorname{PF}(S)$, so $a=F/2+m_j\in S$. Moreover, $a+x=F+m_j\in S$ and $a+2x=F+x+m_j\in S$.

Suppose that the arithmetic sequence $(a,a+x,a+2x)$ is reducible. Then it is the sum of two arithmetic sequences with one step, so there exist $b,c\in I^*$ such that $a=b+c$. Thus $b,b+x,c,c+x\in S$.

We claim that $b-m_j\notin S$ and $b+x-m_j\notin S$. Indeed, if $b-m_j\in S$, then $F=(b-m_j)+(c+x)\in S$, a contradiction. Similarly, if $b+x-m_j\in S$, then $F=(b+x-m_j)+c\in S$, again a contradiction.

It follows that no expression of either $b$ or $b+x$ in terms of the minimal generators of $S$ can involve $m_j$. Hence $b,b+x\in\langle\operatorname{msg}(S)\setminus\{m_j\}\rangle$. Consequently, $g_j\mid b$ and $g_j\mid b+x$, and therefore $g_j\mid x$.

Thus, if $g_j\nmid x$, the sequence $(a,a+x,a+2x)$ is irreducible, whence by \cite[Remark~15]{GL} $I$ is Huneke--Wiegand.
\end{proof}

As a consequence of the previous proposition, we get the following result.

\begin{corollary}\label{divisibility-condition}
Let $S$ be an irreducible numerical semigroup and let $I=\{0,x\}+S$, where $x\in\mathbb{N}\setminus S$. If $I$ is not Huneke--Wiegand, then $d(S)\mid x$.
\end{corollary}

\begin{proof}
By Proposition~\ref{divisibility-obstruction}, one has $g_j\mid x$ for every $j\in\{1,\ldots,e\}$. Hence $d(S)=\operatorname{lcm}(g_1,\ldots,g_e)$ divides $x$.
\end{proof}

We now focus on conditions concerning $F-x$ and $F-2x$, which in turn will provide a interval of choices for $x$ so that $I$ is Huneke--Wiegand.

\begin{lemma}\label{forbidden-generators} 
Let $S$ be an irreducible numerical semigroup with Frobenius number $F$, and let $I=\{0,x\}+S$ with $x\in\mathbb{N}\setminus S$ and $x\notin\{F,F/2,F/4\}$. If 
\[
F-x\notin S\setminus\operatorname{msg}(S) \quad\text{or}\quad F-2x\notin S\setminus\operatorname{msg}(S), 
\] 
then $I$ is Huneke--Wiegand. In particular, if $x>F/2-\operatorname{m}(S)$, then $I$ is Huneke--Wiegand.
\end{lemma} 

\begin{proof} 
Suppose, to the contrary, that $I$ is not Huneke--Wiegand. 

We first note that $I^*_0$ is not irreducible. Indeed, if $I^*_0$ were irreducible, then, since $I^*_0\subseteq S$ and both semigroups have the same Frobenius number, the maximality of irreducible numerical semigroups with fixed Frobenius number would imply $I^*_0=S$; see \cite[Theorem~4.2]{GR}. Hence $x+s\in S$ for every nonzero $s\in S$, so $x\in\operatorname{PF}(S)$. Since $S$ is irreducible, this would force $x\in\{F,F/2\}$, contrary to our assumption.
	
Thus $I^*_0$ is not irreducible. Since every numerical semigroup of embedding dimension two is symmetric, and hence irreducible, see \cite[Corollary~4.7]{GR}, it follows that $I^*_0$ has more than two minimal generators. Hence we may choose $a\in\operatorname{msg}(I^*_0)$ such that $a\neq F-2x$ and, in the pseudo-symmetric case, $a\neq F/2-2x$.

Since $I$ is not Huneke--Wiegand and $a+2x\neq F/2$, Proposition~\ref{irreducible-reflected-criterion} implies that $s=F-a-2x\in S$. Moreover, $s\neq0$, since $a\neq F-2x$.

Now $a\in I^*$, so $a\in S$ and $a+x\in S$. Hence $F-2x=a+s\in S$ and $F-x=(a+x)+s\in S$. Both are sums of two nonzero elements of $S$. Therefore neither $F-2x$ nor $F-x$ is a minimal generator of $S$. Thus $F-x,F-2x\in S\setminus\operatorname{msg}(S)$. 

This proves the contrapositive of the first assertion. Notice that we have also shown that if $I$ is not Huneke--Wiegand, then $F-2x=a+s$ with $a,s\in S\setminus\{0\}$. Hence, $F-2x\geq2\operatorname{m}(S)$. Thus, if $x>F/2-\operatorname{m}(S)$, then $I$ must be Huneke--Wiegand. 
\end{proof}

For irreducible $S$, equality holds in the bound of
Corollary~\ref{cor:max-gen-non-HW} whenever $I$ is not Huneke--Wiegand.

\begin{corollary}\label{max-Istar-positive}
Let $S$ be an irreducible numerical semigroup with Frobenius number $F$, and let $I=\{0,x\}+S$, with $x\in\mathbb{N}\setminus S$. If $I$ is not Huneke--Wiegand, then
\[
\max\operatorname{msg}(I^*_0)=F-2x.
\]
\end{corollary}

\begin{proof}
By Lemma~\ref{F/2,F/4}, one has $x\notin\{F,F/2,F/4\}$. Hence Lemma~\ref{forbidden-generators} gives $F-2x,F-x\in S\setminus\operatorname{msg}(S)$, and so $F-2x\in I^*$.

We claim that $F-2x\in\operatorname{msg}(I^*_0)$. If $F-2x=p+q$ with nonzero $p,q\in I^*_0$, then $p,q\in I^*$. Thus $p+x,q+x\in S$, and consequently $F=(p+x)+(q+x)\in S$, a contradiction.

Finally, since $I$ is not Huneke--Wiegand, by Corollary~\ref{cor:max-gen-non-HW}, every element of $\operatorname{msg}(I^*_0)$ is at most $F-2x$. Therefore $\max\operatorname{msg}(I^*_0)=F-2x$.
\end{proof}

We now derive restrictions depending only on the ambient semigroup rather than on the shift $x$.

By the contrapositive of \cite[Proposition~2.8]{H-1996}, if a numerical semigroup $S$ has a minimal generator $u>\operatorname{F}(S)$, then 
\[
\mu_S(I)\mu_S(I^*)>\mu_S(I+I^*)
\] 
for every non-principal relative ideal $I$ of $S$. Hence every relative ideal of $S$ is Huneke--Wiegand. For irreducible numerical semigroups and two-generated relative ideals, the following result strengthens this criterion by replacing the bound $u>\operatorname{F}(S)$ with the weaker bound $u>\operatorname{F}(S)-\operatorname{m}(S)$.

\begin{proposition}\label{large-generator} 
Let $S$ be an irreducible numerical semigroup with Frobenius number $F$ and multiplicity $m=\operatorname{m}(S)$. Assume that there exists $u\in\operatorname{msg}(S)$ such that $u>F-m$. Then every two-generated relative ideal of $S$ is Huneke--Wiegand.
\end{proposition} 

\begin{proof}
Suppose that $I$ is not Huneke--Wiegand. By translation, write
$I=\{0,x\}+S$. Lemma~\ref{F/2,F/4} excludes the exceptional
shifts, and Lemma~\ref{forbidden-generators} gives
$F-x,F-2x\notin\operatorname{msg}(S)$. Hence $u+x,u+2x\ne F$.

Since $u\ge m$ and $u>F-m$, one has $u>F/2$.
Take $z\in \{u+x,u+2x\}$. Then, $z$ is larger than $F/2$ and $F-m$.
If $z$ is a gap, Frobenius duality would give
$F-z\in S$ with $F-z<m$, forcing $F-z=0$, a contradiction.
Thus, $u\in I^*$ and $u+2x\in S$.
Moreover, $u$ cannot be expressed as two non-zero elements in $I^*_0\subseteq S$, and consequently $u\in \operatorname{msg}(I^*_0)$.
Proposition~\ref{minGenCriterion} now gives a contradiction.
\end{proof}

We next use the tree $\mathcal G(F)$ of irreducible numerical semigroups with fixed Frobenius number $F$, introduced by Blanco and Rosales \cite{BR}. By \cite[Theorem~2.9]{BR}, the children of a vertex $S$ are obtained by replacing certain minimal generators $u\in\operatorname{msg}(S)$ by $F-u$, and one of the required conditions is $F-u<\operatorname{m}(S)$.

\begin{corollary}\label{leaf}
Let $S$ be an irreducible numerical semigroup with Frobenius number $F$. If $S$ is not a leaf of the tree $\mathcal G(F)$, then every two-generated relative ideal of $S$ is Huneke--Wiegand.
\end{corollary}

\begin{proof}
If $S$ is not a leaf of $\mathcal G(F)$, then $S$ has a child. By \cite[Theorem 2.9]{BR}, there exists $u\in\operatorname{msg}(S)$ such that $F-u<\operatorname{m}(S)$, or equivalently $u>F-\operatorname{m}(S)$. The result follows from Proposition~\ref{large-generator}.
\end{proof}

Collecting the preceding restrictions yields the following reduction theorem.

\begin{theorem}\label{reduction-theorem}
Let $S$ be an irreducible numerical semigroup with Frobenius number
$F$, and let $I$ be a two-generated relative ideal of $S$. If
$I$ is not Huneke--Wiegand, then, up to translation,
\[
I=\{0,x\}+S
\]
for some $x\in\mathbb{N}\setminus S$, and the following necessary conditions hold:
\begin{enumerate}[(i)]
\item $S$ is a leaf of $\mathcal G(F)$ and is not a complete
intersection;
\item $x\notin\{F,F/2,F/4\}$;
\item $x\leq F/2-\operatorname{m}(S)$;
\item $F-x,F-2x\in S\setminus\operatorname{msg}(S)$;
\item $\max\operatorname{msg}(I^*_0)=F-2x$;
\item $d(S)\mid x$;
\item $\operatorname{m}(S)\ge9$.
\end{enumerate}
\end{theorem}

\begin{proof}
By Lemma~\ref{translationHW}, we may assume that $I=\{0,x\}+S$ for some $x\in\mathbb{N}\setminus S$. By Corollary~\ref{leaf}, the semigroup $S$ must be a leaf of $\mathcal G(F)$, and by \cite[Corollary~22]{GL}, it cannot be a complete intersection. Lemma~\ref{F/2,F/4} gives $x\notin\{F,F/2,F/4\}$. Lemma~\ref{forbidden-generators} gives $x\leq F/2-\operatorname{m}(S)$ and $F-x,F-2x\in S\setminus\operatorname{msg}(S)$. Corollary~\ref{max-Istar-positive} yields $\max\operatorname{msg}(I^*_0)=F-2x$. Finally, Corollary~\ref{divisibility-condition} gives $d(S)\mid x$, and Proposition~\ref{known-multiplicity-bound} gives $\operatorname{m}(S)\ge9$.
\end{proof}

\begin{corollary}\label{filtered-characterization}
Let $S$ be an irreducible numerical semigroup with Frobenius number $F$, and let $I=\{0,x\}+S$ with $x\in\mathbb{N}\setminus S$. If any of the seven conditions in Theorem~\ref{reduction-theorem} fails, then $I$ is Huneke--Wiegand. If all seven hold, then
\[
I\text{ is Huneke--Wiegand} \quad\Longleftrightarrow\quad \bigl((\operatorname{msg}(I^*_0)\setminus\{F-2x\})+2x\bigr) \cap S\ne\emptyset.
\]
Equivalently, in the latter case one may test whether
$\beta_k>\gamma_k$ for some $k$.
\end{corollary}

\begin{proof}
The first assertion is the contrapositive of Theorem~\ref{reduction-theorem}. When all seven conditions hold, $F-2x$ is a minimal generator of $I^*_0$, but its translate by $2x$ is $F\notin S$. It can therefore be omitted from the test in Proposition~\ref{minGenCriterion}. The threshold formulation is Theorem~\ref{effective-characterization}.
\end{proof}

In Pham's example, the identity $D_{14}=I^*+I^*$ established in the
proof of Proposition~\ref{pham-certificate} gives $\beta_k=\gamma_k$
in every residue class.

%%%%%%%%%%%%%%%%%%%%%%%%%%%%%%%%%%%%%%%%%%%%%%%%%%%%%%%%%%%%%%%%%%%%%%
%%%%%%%%%%%%%%%%%%%%%%%%%%%%%%%%%%%%%%%%%%%%%%%%%%%%%%%%%%%%%%%%%%%%%%
\section{A polyhedral formulation in Kunz coordinates}

We express the threshold characterization in Kunz coordinates, relating it to the polyhedral description of irreducible numerical semigroups with fixed multiplicity and Frobenius number in \cite{BOR} and to the description of normalized relative ideals in \cite[Theorem~4.4]{CDG}. Besides showing that the torsion length is affine on finitely many rational polyhedral regions, this formulation makes the reduction in independent Kunz coordinates explicit and permits branchwise integer-feasibility tests. We first fix the multiplicity, Frobenius number, and shift, and then give a uniform formulation in which only the multiplicity is fixed.

Throughout this section, $S$ is irreducible and $I=\{0,x\}+S$, where $x\in\mathbb N\setminus S$.

%%%%%%%%%%%%%%%%%%%%%%%%%%%%%%%%%%%%%%%%%%%%%%%%%%%%%%%%%%%%%%%%%%%%%%
\subsection{Fixed multiplicity, Frobenius number, and shift}

With the multiplicity, Frobenius number, and shift fixed, we use the threshold formulas to express the torsion length as a piecewise affine function of the Kunz coordinates.

Write $w_i=\kappa_i m+i$ for $0\leq i<m$. Thus $\kappa_0=0$, and $(\kappa_1,\ldots,\kappa_{m-1})$ is the Kunz coordinate vector of $S$. If $x=qm+r$, where $q\in\mathbb{N}$ and $1\leq r<m$, then, with subscripts read modulo $m$,
\[
\alpha_i=m\max\left\{\kappa_i,\kappa_{i+r}-q-\left\lfloor\frac{i+r}{m}\right\rfloor\right\}+i.
\]

Let $\mathcal I(m,F)$ denote the set of irreducible numerical semigroups with multiplicity $m$ and Frobenius number $F$. Assume that $\mathcal I(m,F)\neq\emptyset$. The classical Kunz inequalities characterize numerical semigroups of multiplicity $m$; see \cite{Kunz,RGGB}. Adding the Frobenius constraints and the genus equality characterizing irreducibility, as in \cite{BOR}, we obtain that the Kunz vectors of the semigroups in $\mathcal I(m,F)$ are precisely the integer vectors satisfying
\begin{equation}\label{eq:kunz-ineq}
\begin{aligned}
\sum_{i=1}^{m-1}\kappa_i&=\left\lceil\frac{F+1}{2}\right\rceil,\\
\kappa_i&=\frac{F-i}{m}+1 &&\text{if }i\equiv F\pmod m,\\
\kappa_i&\geq1 &&\text{for }1\leq i<m,\\
m\kappa_i+i&\leq F+m-1 &&\text{if }i\not\equiv F\pmod m,\\
\kappa_i+\kappa_j-\kappa_{i+j-m\lfloor(i+j)/m\rfloor}&\geq-\left\lfloor\frac{i+j}{m}\right\rfloor &&\text{if }1\leq i\leq j<m\text{ and }i+j\neq m.
\end{aligned}
\end{equation}
Let $f\in\{1,\ldots,m-1\}$ be the residue of $F$ modulo $m$. For $m\geq3$, the Frobenius equality fixes $\kappa_f=(F-f)/m+1$, and the genus equality fixes one further coordinate once the other $m-3$ coordinates have been chosen. Thus, for fixed $(m,F,x)$, at most $m-3$ Kunz coordinates are independent. When $m=2$, the sole Kunz coordinate is already fixed by $F$.

The inequalities of \cite[Theorem~4.4]{CDG} characterize normalized relative ideals through their Kunz coordinates. These inequalities are linear jointly in the coordinates of the ideal and those of the ambient semigroup. For the two-generated ideals considered here, the formulas in Section~\ref{sec:apery} express the required Ap\'ery data for duals, sums, and intersections through maxima and minima of affine functions. We use these explicit formulas to obtain the polyhedral regions below.

\begin{proposition}\label{polyhedral-characterization}
Fix $m$, $F$, and a positive integer $x$. On the Kunz vectors of $S\in\mathcal I(m,F)$ with $x\notin S$, the function $\lambda(S,x)$ is piecewise affine with respect to a finite rational polyhedral cover. Consequently, the Huneke--Wiegand and non-Huneke--Wiegand cases are finite unions of sets of integer points of rational polyhedra.
\end{proposition}

\begin{proof}
If $x\equiv0\pmod m$, then $x\in S$, so there are no admissible semigroups. Otherwise, write $x=qm+r$, where $q\in\mathbb N$ and $1\leq r<m$. Since $m$ and $x$ are fixed, so are $q$ and $r$. The condition $x\notin S$ is equivalent to $x<w_r=m\kappa_r+r$, and hence to $q<\kappa_r$. At integer points, this is equivalent to $\kappa_r\geq q+1$. We therefore impose \eqref{eq:kunz-ineq} for $\mathcal I(m,F)$ together with this linear inequality.

Each $\alpha_i$ and $\gamma_i$ is the maximum of finitely many affine functions of the Kunz coordinates. Choose an affine expression attaining each maximum, and then, for every $k$, choose a pair attaining the minimum defining $\beta_k$. The corresponding linear inequalities give finitely many rational polyhedra on each of which all the thresholds are affine.

Hence
\[
L=\frac1m\sum_{k=0}^{m-1}(\beta_k-\gamma_k)
\]
is affine on each such polyhedron. By Proposition~\ref{torsion-length}, at every admissible integer point one has $L=\lambda(S,x)$. Therefore $L\geq1$ corresponds to the Huneke--Wiegand case and $L=0$ to its failure. Ties may produce overlaps, but the affine expressions agree there.
\end{proof}

On each polyhedron in the proof, adding $L=0$ and requiring integer coordinates gives an integer linear feasibility problem whose solutions are exactly the non-Huneke--Wiegand cases in that region; adding $L\geq1$ gives the Huneke--Wiegand cases. An admissible integer point is a witness of feasibility. To certify that no non-Huneke--Wiegand pair exists for the fixed $(m,F,x)$, it suffices to establish integer infeasibility of $L=0$ on every branch. An exact integer-programming solver with proof output can provide verifiable certificates for those infeasible branches.

For fixed $F$, only finitely many numerical semigroups occur. We now remove this restriction and allow the Frobenius number and the shift to vary while keeping the multiplicity fixed.

%%%%%%%%%%%%%%%%%%%%%%%%%%%%%%%%%%%%%%%%%%%%%%%%%%%%%%%%%%%%%%%%%%%%%%
\subsection{A uniform formulation at fixed multiplicity}

At fixed multiplicity, we obtain a uniform polyhedral description by adjoining two integer variables to the Kunz vector to encode the Frobenius number and the shift.

\begin{theorem}\label{uniform-polyhedral}
Fix $m\geq2$. For each $r,f\in\{1,\ldots,m-1\}$ and $\varepsilon\in\{0,1\}$, the pairs $(S,x)$ satisfying
\[
x=qm+r\notin S,
\qquad
\operatorname{F}(S)=m\kappa_f+f-m=2h+\varepsilon,
\]
with $S$ irreducible of multiplicity $m$, are encoded by the integer points of an effectively described finite family of rational polyhedra in $(\kappa_1,\ldots,\kappa_{m-1},q,h)$. On each polyhedron, $\lambda(S,x)$ is affine. The number of polyhedra is bounded in terms of $m$ alone.
\end{theorem}

\begin{proof}
Set $\kappa_0=0$ and $w_i=m\kappa_i+i$. Impose the Kunz inequalities, with $\kappa_i\geq1$ for $i>0$ and $q,h\geq0$, together with
\[
\begin{aligned}
w_i&\leq w_f-1 &&(i\neq f), \qquad&
w_f-m&=2h+\varepsilon,\\
\sum_{i=1}^{m-1}\kappa_i&=h+1,&&&
qm+r&\leq w_r-1.
\end{aligned}
\]
Then $w_f$ is the largest Ap\'ery element, $\operatorname{F}(S)=2h+\varepsilon$, the genus equality ensures irreducibility, and $x=qm+r\notin S$.

Since the subscripts are read modulo $m$, we have $w_{i+r+qm}=w_{i+r}$ and $w_{i+2r+2qm}=w_{i+2r}$. Substituting $x=qm+r$ in the threshold formulas gives
\[
\begin{aligned}
\alpha_i&=\max\{w_i,w_{i+r}-qm-r\},\\
\gamma_i&=\max\{w_i,w_{i+r}-qm-r,w_{i+2r}-2qm-2r\}.
\end{aligned}
\]
Applying the finite branching argument from Proposition~\ref{polyhedral-characterization} yields a finite family of rational polyhedra on each of which all the thresholds are affine. Hence $m^{-1}\sum_{k=0}^{m-1}(\beta_k-\gamma_k)$ is affine on each polyhedron and equals $\lambda(S,x)$ at its integer points by Proposition~\ref{torsion-length}. Since all branching choices involve only indices in $\{0,\ldots,m-1\}$, the number of polyhedra depends only on $m$.
\end{proof}

Theorem~\ref{uniform-polyhedral} deals with the integer points of the polyhedra: arbitrary real points need not correspond to numerical semigroups, and no claim is made about the efficiency of enumerating the regions. In the representation $F=2h+\varepsilon$, the parameter $\varepsilon$ records the parity of $F$, and $h=\lfloor F/2\rfloor$.

For $m\leq8$, Proposition~\ref{known-multiplicity-bound} implies that every admissible integer point represents a Huneke--Wiegand pair. For $m\geq9$, any non-Huneke--Wiegand pair represented by an admissible
integer point satisfies the restrictions in
Theorem~\ref{reduction-theorem}.

%%%%%%%%%%%%%%%%%%%%%%%%%%%%%%%%%%%%%%%%%%%%%%%%%%%%%%%%%%%%%%%%%%%%%%
%%%%%%%%%%%%%%%%%%%%%%%%%%%%%%%%%%%%%%%%%%%%%%%%%%%%%%%%%%%%%%%%%%%%%%
\section{Examples and applications}

We illustrate the threshold criterion with examples of positive
and zero torsion, use gluing to construct an infinite family of
failures at fixed multiplicity, and prove that every symmetric
numerical semigroup of multiplicity at most nine is Huneke--Wiegand.

%%%%%%%%%%%%%%%%%%%%%%%%%%%%%%%%%%%%%%%%%%%%%%%%%%%%%%%%%%%%%%%%%%%%%%
\subsection{Equality of generator counts with nonzero torsion}

We begin with an example in which the generator counts are equal and the Apéry thresholds detect nonzero torsion.

\begin{example}\label{equal-counts-example}
Consider the symmetric semigroup $S=\langle10,14,15,21\rangle$
and $I=\{0,1\}+S$, listed in \cite[Example~3.1]{HS-2004}.
As relative ideals of $S$,
\[
I^*=\{14,20\}+S,\qquad I+I^*=\{14,15,20,21\}+S.
\]
The displayed generating sets are minimal, so
\[
\mu_S(I)\mu_S(I^*)=2\cdot2=4=\mu_S(I+I^*).
\]
Nevertheless, $I$ is Huneke--Wiegand by
Proposition~\ref{minGenCriterion}(ii). Indeed,
$29,30,31\in S$, whereas $29\notin I^*+I^*$: since
$\min(I^*)=14$, a decomposition of $29$ would require the
summands $14$ and $15$, but $15\notin I^*$ because $16\notin S$.

For completeness, the Ap\'ery vector, ordered by residues modulo
$10$, is
\[
(w_0,\ldots,w_9)=(0,21,42,43,14,15,36,57,28,29).
\]
The thresholds in Theorem~\ref{effective-characterization} satisfy
\[
\beta_k-\gamma_k=
\begin{cases}
20,& k=1,9,\\
0,& \text{otherwise}.
\end{cases}
\]
Thus $\lambda(S,1)=4$; the irreducible arithmetic sequences
start at $29,39,41,51$. Notice that $29$ is not a minimal
relative-ideal generator of $I^*$, since $29=14+15$, but it is
a minimal generator of $I^*_0$. Thus $29$ is among the additive minimal generators tested in Proposition~\ref{minGenCriterion}(iii), whereas the sufficient condition~\eqref{generator-count-criterion} compares the numbers of minimal generators of $I$, $I^*$, and $I+I^*$ as $S$-relative ideals.
\end{example}

This example illustrates a distinction already emphasized in
\cite[p.~3067]{H-1996}. The next example has zero torsion,
which is detected by the same criterion.

%%%%%%%%%%%%%%%%%%%%%%%%%%%%%%%%%%%%%%%%%%%%%%%%%%%%%%%%%%%%%%%%%%%%%%
\subsection{Ap\'ery thresholds and minimal generators in Pham's counterexample}

Let $S$ be the symmetric numerical semigroup in Pham's
counterexample~\cite{Pham}.\footnote{Craig Huneke independently
verified this example. See his
\href{https://github.com/sonpham-org/huneke-wiegand-candidate-verification/blob/main/docs/independent_verification_huneke.pdf}{verification note}.}
Its minimal generating set is
\[
\begin{split}
G=\{&56,57,58,63,64,70,71,72,73,74,75,76,77,78,79,80,81,82,83,\\
    &87,89,90,93,95,96,97\}.
\end{split}
\]
Its multiplicity is $56$ and its Frobenius number is $181$.
Scaling $(t^{56},t^{70})$ by $t^{-56}$ gives $(1,t^{14})$,
so we take $I=\{0,14\}+S$.

Applying Theorem~\ref{effective-characterization} to all $91$ gaps of
$S$ shows that $14$ is the only gap $x$ for which $\{0,x\}+S$ is not
Huneke--Wiegand. A GAP verification of this uniqueness claim, based on
\cite[Remarks~3 and~4]{GL}, is available online.\footnote{\url{https://github.com/sonpham-org/huneke-wiegand-candidate-verification/issues/1}.}

In the proof of the following proposition, we establish that
$D_{14}=I^*+I^*$. This equality gives $\beta_k=\gamma_k$ in every
residue class and, by Theorem~\ref{effective-characterization},
certifies that $I$ is not Huneke--Wiegand. We also determine the
minimal generators of $I^*_0$, using Corollary~\ref{max-Istar-positive}
to identify the largest one.

\begin{proposition}\label{pham-certificate}
For this pair,
\[
\operatorname{msg}(I^*_0)
=\{56,57,58,63,64,73,75,76,79,81,82,83,153\}.
\]
Every element of $\operatorname{msg}(I^*_0)+28$ is a gap of $S$.
In particular, $I$ is not Huneke--Wiegand and
$\max\operatorname{msg}(I^*_0)=153=181-2\cdot14$.
\end{proposition}

\begin{proof}
Write
\[
B=\{56,57,58,63,64,73,75,76,79,81,82,83\}
\] 
and $C=[112,116]\cup[119,122]\cup[126,152]\cup[154,166]$. By \cite[Lemmas~2.1 and~3.2]{Pham}, one has $I^*=B+S$ and $B+B=C$.

Put $D_{14}=\{a\in\mathbb Z:a,a+14,a+28\in S\}$. By \cite[Lemma~3.2]{Pham}, one has \[ I^*\cap(14+I^*)=(14+C)+S. \] Since $14+D_{14}=I^*\cap(14+I^*)$, it follows that $D_{14}=C+S$. On the other hand, $I^*+I^*=(B+S)+(B+S)=(B+B)+S=C+S$. Hence $D_{14}=I^*+I^*$, and Theorem~\ref{effective-characterization} shows that $I$ is not Huneke--Wiegand; in fact, $\lambda(S,14)=0$.

Since $S$ is symmetric, it is irreducible, and
Corollary~\ref{max-Istar-positive} gives
$\max\operatorname{msg}(I^*_0)=F-2x=153$.
The membership description in \cite[Lemmas~2.1 and~3.2]{Pham} is
\[
\begin{split}
I^*={}&B\cup[112,116]\cup[119,122]\cup[126,166]\\
     &{}\cup[168,180]\cup[182,\infty).
\end{split}
\]
The elements of $B$ are smaller than $2\min(I^*)=112$, so none
belongs to $I^*+I^*$. Every element of $I^*$ between $112$ and
$152$ belongs to $C=B+B$. Since $\max\operatorname{msg}(I^*_0)=153$, the identity
$\operatorname{msg}(I^*_0)=I^*\setminus(I^*+I^*)$ gives
$\operatorname{msg}(I^*_0)=B\cup\{153\}$. Since $I$ is not Huneke--Wiegand, the pair satisfies the seven
conditions in Theorem~\ref{reduction-theorem}. As $F-2x=153$,
Corollary~\ref{filtered-characterization} gives
$(B+28)\cap S=\emptyset$. The remaining generator satisfies
$153+28=F\notin S$.
\end{proof}

The same semigroup also illustrates the positive outcome. For
$K=\{0,1\}+S$, one has $56\in K^*$, since $56,57\in S$.
As $56$ is the smallest positive element of $S$, it is a minimal
generator of $K^*\cup\{0\}$. Since $56+2=58\in S$,
Proposition~\ref{minGenCriterion} shows that $K$ is
Huneke--Wiegand. Thus the two shifts $1$ and $14$ in this
single symmetric semigroup give different outcomes.

For $I=\{0,14\}+S$, the restrictions in
Theorem~\ref{reduction-theorem} can be seen explicitly:
$F-x=167=70+97$, $F-2x=153=56+97$, and
$14\leq181/2-56$. In particular, $S$ is a
non-complete-intersection leaf of $\mathcal G(181)$. Deleting any
one generator from $G$ leaves gcd $1$, so $d(S)=1$.

Notice also that $B$ generates $I^*$ as an $S$-relative ideal,
whereas $B\cup\{153\}$ is the minimal generating set of the
additive semigroup $I^*_0$. Indeed, $153=56+97$ with $97\in S$,
so $153$ is redundant as a relative-ideal generator of $I^*$;
however, $97\notin I^*$, and $153$ is an atom of $I^*_0$.

\begin{remark}
Santiba\~nez-Leal proves computationally that Pham's pair is the unique normalized symmetric pair at the minimum Frobenius number $181$ \cite[Theorems~6.1 and~7.2]{SL}. His infinite family consists of the numerical semigroups $S_p$ with $\operatorname{m}(S_p)=24p$, $\operatorname{F}(S_p)=78p-1$, and shift $6p$, for $p\geq4$ \cite[Theorem 9.2]{SL}. For the corresponding two-generated ideals, we write $I_p=\{0,6p\}+S_p$. By Theorem~\ref{reduction-theorem}, each $S_p$ is therefore a non-complete-intersection leaf, while Corollary~\ref{max-Istar-positive} gives $\max\operatorname{msg}(I_p^*\cup\{0\})=66p-1$.
\end{remark}

We next use gluing both to transfer the Huneke--Wiegand property and to construct new families of non-Huneke--Wiegand pairs.

%%%%%%%%%%%%%%%%%%%%%%%%%%%%%%%%%%%%%%%%%%%%%%%%%%%%%%%%%%%%%%%%%%%%%%
\subsection{Gluing and fixed multiplicity}

Recall that we say that a numerical semigroup $S$ is a gluing of the numerical semigroups $S_1$ and $S_2$ if there exists $a_1\in S_2\setminus\operatorname{msg}(S_2)$, $a_2\in S_1\setminus\operatorname{msg}(S_1)$, with $\gcd(a_1,a_2)=1$ and $S=a_1S_1+a_2S_2$ (see \cite[Chapter~9]{GR} for a basic introduction on gluings of numerical semigroups).

The gluing equivalence of \cite[Proposition~10]{GL} allows us to transfer the Huneke--Wiegand property between a numerical semigroup and suitable extensions of its relative ideals. More precisely, if $S=dT+b\mathbb N$ is a gluing and $J$ is a relative ideal of $T$, then the extended relative ideal $dJ+b\mathbb N$ is Huneke--Wiegand if and only if $J$ is. We combine this equivalence with the divisibility obstruction of Proposition~\ref{divisibility-obstruction}.

For a gluing $S=dT+b\mathbb N$, the set $\{b\}\cup d\operatorname{msg}(T)$ generates $S$, and every minimal generator of $S$ other than $b$ is divisible by $d$.

\begin{proposition}\label{gluing-transfer}
Let $S=dT+b\mathbb N$ be a gluing of a numerical semigroup $T$ and $\mathbb N$, with $d\geq2$ and $\gcd(d,b)=1$. Assume that $S$ is irreducible. If every two-generated relative ideal of $T$ is Huneke--Wiegand, then every two-generated relative ideal of $S$ is Huneke--Wiegand.
\end{proposition}

\begin{proof}
Suppose that $I$ is a two-generated relative ideal of $S$ that is not Huneke--Wiegand. By Lemma~\ref{translationHW}, we may write $I=\{0,x\}+S$ with $x\in\mathbb N\setminus S$. Deleting $b$ from $\operatorname{msg}(S)$ leaves only multiples of $d$, so the gcd of the remaining generators is divisible by $d$. Proposition~\ref{divisibility-obstruction} therefore implies $d\mid x$. Write $x=dy$. Since $x\notin S$, one has $y\notin T$, and $I=d(\{0,y\}+T)+b\mathbb N$. By hypothesis, the non-principal relative ideal $\{0,y\}+T$ is Huneke--Wiegand. By \cite[Proposition~9]{GL}, its extension $I$ is Huneke--Wiegand, a contradiction.
\end{proof}

In particular, Proposition~\ref{known-multiplicity-bound} shows that the conclusion of Proposition~\ref{gluing-transfer} holds whenever $\operatorname{m}(T)\leq8$.

Conversely, starting with a non-Huneke--Wiegand pair, the same gluing equivalence produces new failures. Applying it to Pham's pair gives the following infinite family of fixed multiplicity.

\begin{corollary}\label{fixed-multiplicity-family}
Let $S$ be Pham's semigroup. For every odd integer $c\geq183$, put
\[
S_c=2S+c\mathbb N,\qquad I_c=\{0,28\}+S_c.
\]
Then $S_c$ is symmetric, $\operatorname{m}(S_c)=112$, $\operatorname{F}(S_c)=c+362$, and $I_c$ is not Huneke--Wiegand. Moreover, $S_c$ is a non-complete-intersection leaf of $\mathcal G(c+362)$ and $\max\operatorname{msg}(I_c^*\cup\{0\})=c+306$. Consequently, multiplicity $112$ admits infinitely many normalized non-Huneke--Wiegand pairs.
\end{corollary}

\begin{proof}
Since $c>181=\operatorname{F}(S)$, one has $c\in S$, and since $c>\max G=97$, one has $c\notin\operatorname{msg}(S)$. Moreover, $\gcd(2,c)=1$, so $S_c$ is a gluing of $S$ and $\mathbb N$. Since both are symmetric, \cite[Proposition~9.11]{GR} shows that $S_c$ is symmetric. Its multiplicity is $\operatorname{m}(S_c)=\min\{2\cdot56,c\}=112$, and \cite[Proposition~2.17]{GR} gives $\operatorname{F}(S_c)=2\operatorname{F}(S)+c=c+362$.

The ideal $I_c$ is the extension $2I+c\mathbb N$ of $I=\{0,14\}+S$. By \cite[Proposition~10]{GL}, it is Huneke--Wiegand if and only if $I$ is. Proposition~\ref{pham-certificate} therefore shows that $I_c$ is not Huneke--Wiegand. Theorem~\ref{reduction-theorem} implies that $S_c$ is a non-complete-intersection leaf of $\mathcal G(c+362)$, and Corollary~\ref{max-Istar-positive} gives $\max\operatorname{msg}(I_c^*\cup\{0\})=(c+362)-2\cdot28=c+306$. Distinct values of $c$ give distinct Frobenius numbers and hence distinct pairs.
\end{proof}

%%%%%%%%%%%%%%%%%%%%%%%%%%%%%%%%%%%%%%%%%%%%%%%%%%%%%%%%%%%%%%%%%%%%%%
\subsection{The symmetric case at multiplicity nine}

We finally apply the structural restrictions and the effective characterization to the first remaining multiplicity not covered by the general bound. The symmetry relations for the Ap\'ery set turn the relevant Kunz inequalities into equalities and impose strong restrictions on the thresholds. The following auxiliary statements yield the result without bounding the Frobenius number or enumerating numerical semigroups.

Let $S$ be a symmetric numerical semigroup with $\operatorname{m}(S)=9$. Put $F=\operatorname{F}(S)$, let $f\in\{1,\ldots,8\}$ be the residue of $F$ modulo $9$, and write $\operatorname{Ap}(S,9)=\{w_0,\ldots,w_8\}$, with subscripts modulo $9$.

Let $x\in\mathbb N\setminus S$, put $I=\{0,x\}+S$, and set $r\equiv x\pmod9$, $1\leq r\leq8$, and $\Delta_i=w_{i+r}-w_i-x$.

\begin{lemma}\label{threshold-consequences-nine}
For every $i$, one has $w_i+w_{f-i}=w_f=F+9$ and
$\Delta_i=\Delta_{f-r-i}$. Moreover, $\Delta_0>0$ and $\Delta_{-r}<0$. The thresholds satisfy $\alpha_i=\max\{w_i,w_{i+r}-x\}$, $\gamma_{f-r}=w_f-x$, and $\beta_{f-r}-\gamma_{f-r}=\min_i|\Delta_i|$. If $I$ is not Huneke--Wiegand and $I^*=\{b_1,\ldots,b_t\}+S$ minimally, then $t=3$, the nine integers $b_j,b_j+x,b_j+2x$ have distinct residues modulo $9$, and each $b_j$ equals $\alpha_i$ in its residue class. Moreover, each $b_j$ is a minimal generator of $I^*_0$ and $b_j+2x\notin S$.
\end{lemma}

\begin{proof}
By \cite[Propositions~2.12 and~4.10]{GR}, the largest element of
$\operatorname{Ap}(S,9)$ is $F+9=w_f$, and $w_f-w_i$ belongs to
$\operatorname{Ap}(S,9)$. Since $w_f-w_i\equiv f-i\pmod 9$, it equals
$w_{f-i}$. This symmetry gives $\Delta_i=\Delta_{f-r-i}$. Also $\Delta_0=w_r-x>0$ because $x$ is a gap, and $\Delta_{-r}=-w_{-r}-x<0$. The threshold formulas of Section~\ref{sec:apery} yield $\alpha_i=\max\{w_i,w_{i+r}-x\}$ and $\gamma_{f-r}=w_f-x$. Indeed, the other two entries in the maximum defining $\gamma_{f-r}$ are $w_f-w_r$ and $w_f-w_{-r}-2x$, both smaller than $w_f-x$. By the reflection identity, $\alpha_i+\alpha_{f-r-i}=w_f-x+|\Delta_i|$, and therefore $\beta_{f-r}-\gamma_{f-r}=\min_i|\Delta_i|$.

Now suppose that $I$ is not Huneke--Wiegand. Since the strict inequality~\eqref{generator-count-criterion} would imply that $I$ is Huneke--Wiegand, we have $\mu_S(I+I^*)\geq\mu_S(I)\mu_S(I^*)=2t$. On the other hand, $I+I^*=\{b_1,\ldots,b_t,b_1+x,\ldots,b_t+x\}+S$, so $\mu_S(I+I^*)\leq2t$. Therefore equality holds, and this generating set is minimal. These $2t$ elements are distinct and have pairwise distinct residues modulo $9$: indeed, if $c>d$ were two of them with $c\equiv d\pmod 9$, then $c-d\in9\mathbb N\subseteq S$, whence $c\in d+S$, contradicting minimality. Also $t\geq2$ by \cite[Proposition~2.6(2)]{H-1996}, since $I^*$ is not principal. Each $b_j$ is a minimal generator of $I^*_0$. Indeed, if $b_j=u+v$ with nonzero $u,v\in I^*_0$, then $v\in S\setminus\{0\}$ and $b_j\in u+S$, contradicting the minimality of $b_j$ as an $S$-relative generator of $I^*$. So Proposition~\ref{minGenCriterion} gives $b_j+2x\notin S$.

As in the proof of \cite[Proposition~2.16]{H-1996}, the $3t$ integers $b_j,b_j+x,b_j+2x$ have distinct residues. The third block has distinct residues internally, and a congruence between $b_i+2x$ and $b_j+x$ would give one between $b_i+x$ and $b_j$. If $b_i+2x\equiv b_j\pmod9$ and $b_i+2x\geq b_j$, then $b_i+2x\in b_j+S\subseteq S$, a contradiction. Otherwise $b_j=b_i+2x+9n$ for some $n\geq1$; then $b_j-x=b_i+x+9n\in I^*$, which makes $b_j$ redundant as a generator of $I+I^*$. Thus $3t\leq9$. Since the multiplicity of $S$ is $9$,
\cite[Theorem~2.13]{H-1999}
(see also \cite[p.~4729]{HS-2004}) excludes the case $t=2$. Hence $t=3$, and these nine residues exhaust all residue classes modulo $9$. Each $b_j$ therefore equals the least element $\alpha_i$ of $I^*$ in its residue class.
\end{proof}

\begin{proposition}\label{shift-reduction-nine}
Suppose that $I^*=\{b_1,b_2,b_3\}+S$ minimally, that the nine integers $b_j,b_j+x,b_j+2x$ have distinct residues modulo $9$, that each $b_j$ equals $\alpha_i$ in its residue class, and that $b_j+2x\notin S$ for every $j$. Then either $\Delta_i\ne0$ for every $i$, or $\beta_k>\gamma_k$ for some $k$.
\end{proposition}

\begin{proof}
At each relative-generator index $i$, the gap $\alpha_i+2x\notin S$ means $\alpha_i+2x<w_{i+2r}$. Comparing this with $\alpha_i\geq w_i,w_{i+r}-x$ gives $\Delta_i+\Delta_{i+r}>0$ and $\Delta_{i+r}>0$.

First suppose $3\mid r$. The three residue classes generated from each $b_j$ by adding $0,x,2x$ form one of the three cycles of addition by $r$ modulo $9$. Each cycle contains exactly one relative generator, say $\alpha_i$. As $\Delta_i+\Delta_{i+r}+\Delta_{i+2r}=-3x$, the preceding inequalities give $\Delta_{i+r}>0$ and $\Delta_{i+2r}<0$. Hence any zero of $\Delta$ must occur at a relative-generator index. If $\Delta_i=0$, reflection gives $\Delta_h=0$ at $h=f-r-i$, also a relative-generator index. But reflection carries $\Delta_{i+r}>0$ to $\Delta_{h-r}>0$, whereas $h-r=h+2r$ modulo $9$ and the sign rule at $h$ gives $\Delta_{h+2r}<0$. Thus $\Delta$ has no zero when $r=3,6$.

Now suppose $\gcd(r,9)=1$. Set $W_j=w_{jr}$ and reindex the
thresholds and $\Delta$ in the same way, retaining the notation
$\alpha_j,\beta_j,\gamma_j,\Delta_j$. All subscripts are read modulo
$9$. Put $p\equiv fr^{-1}\pmod 9$, where $r^{-1}$ is the inverse of
$r$ modulo $9$. Then $\alpha_j=\max\{W_j,W_{j+1}-x\}$ is the least
element of $I^*$ congruent to $jr$ modulo $9$, and
$\Delta_j=W_{j+1}-W_j-x$. By Lemma~\ref{threshold-consequences-nine},
we have $W_j+W_{p-j}=W_p$, $\Delta_j=\Delta_{p-1-j}$,
$\Delta_0>0$, and $\Delta_8<0$. Also, $W_a+W_b\geq W_{a+b}$
by the defining property of the Ap\'ery set. A generator at index $j$ contributes the three consecutive indices $j,j+1,j+2$ through $b_j,b_j+x,b_j+2x$. These triples are disjoint and cover all nine indices. Once one triple begins at $t$, the other two must begin at $t+3$ and $t+6$ modulo $9$; choosing the representative $t\in\{0,1,2\}$ gives the generator indices $\{t,t+3,t+6\}$. The index $p$ belongs to the block occupied by the $b_j+2x$: if a $b_j$ or $b_j+x$ had index $p$, that element would be in $S$ and hence at least $W_p=F+9$, forcing $b_j+2x\in S$. \mbox{If $p\equiv0\pmod3$}, its block also contains index $0$, so one of the positive integers $b_j+2x$ would be divisible by $9$ and belong to $S$. Thus $p\not\equiv0\pmod3$.

If $p\equiv2\pmod3$, the generator indices are $\{0,3,6\}$. The inequalities for their translates by $2x$ give $\Delta_1,\Delta_4,\Delta_7>0$; reflection and $\Delta_0>0$ also give $\Delta_3,\Delta_6>0$. Thus no two consecutive $\Delta_j$ are nonpositive. On the other hand, $\gamma_p=W_p$, and $\beta_p=W_p$ would require $\alpha_j=W_j$ and $\alpha_{p-j}=W_{p-j}$ for some $j$, by $W_j+W_{p-j}=W_p$. Equivalently, $\Delta_j\leq0$ and $\Delta_{p-j}=\Delta_{j-1}\leq0$, a contradiction. Hence $\beta_p>\gamma_p$ for $p=2,5,8$.

It remains to exclude a zero of $\Delta$ for $p=1,4,7$. Relabel the generators as $b_j=\alpha_j$, $j\in\{2,5,8\}$. Then $b_8=W_8$, $\Delta_0,\Delta_3,\Delta_6>0$, and $W_8+2x<W_1$. Reflection leaves only the following possible zero orbits:
\[
\begin{array}{c|c}
p&\text{possible zero orbits}\\ \hline
1&\{2,7\},\ \{4,5\}\\
4&\{1,2\},\ \{5,7\}\\
7&\{1,5\},\ \{2,4\}
\end{array}
\]
Since $I^*=\{b_2,b_5,b_8\}+S$, we have
\[
\alpha_j=\min_{k\in\{2,5,8\}}\{b_k+W_{j-k}\}.
\]
We also use that $b_k-W_k\in9\mathbb N$: if $W_k\in b_\ell+S$ with $k\ne\ell$, then $b_k$ is redundant.

\emph{Case $p=1$.} If $\Delta_4=\Delta_5=0$, then $b_5=W_5=W_4+x$ and $\alpha_3=W_4-x$. The three candidates for $\alpha_3$ have differences $b_2+W_1-W_4+x>0$, $W_7+2x>0$, and $W_8+x>0$, respectively; the first is positive because $W_1$ is the largest Ap\'ery element. This is impossible. If $\Delta_2=\Delta_7=0$, then $\alpha_7=W_7$ and $b_2=W_2$. The formula for $\alpha_7$ forces $W_2+W_5=W_7$, since the candidate from $b_5$ is at least $W_2+W_5$ and that from $b_8$ exceeds $W_7$. Symmetry gives $2W_5=W_3+W_7$, hence $W_5=W_2+W_3\in b_2+S$, contradicting minimality of $b_5$.

\emph{Case $p=4$.} If $\Delta_1=\Delta_2=0$, then $\alpha_1=W_1$, $b_2=W_2=W_1+x$, and $W_8=2W_1+2x-W_5$. The gap inequality yields $W_5>W_1+4x$. Thus the candidates from $b_2,b_8$ exceed $W_1$ by $W_8+x$, while the remaining candidate is at least $2W_5>W_1$, a contradiction. If $\Delta_5=\Delta_7=0$, then $b_5=W_5$ and $\alpha_7=W_7$. The formula for $\alpha_7$ forces $W_2+W_5=W_7$. Symmetry gives $W_2=2W_5+x$, whence $b_8=b_5+2W_6$, contrary to minimality.

\emph{Case $p=7$.} If $\Delta_1=\Delta_5=0$, the candidates from $b_2,b_8$ exceed $\alpha_1=W_1$ by at least $W_8+x$, so $2W_5=W_1$ is necessary. It gives $W_2=W_5+W_6\in b_5+S$, contradicting minimality of $b_2$. If $\Delta_2=\Delta_4=0$, the candidates from $b_5,b_8$ exceed $\alpha_4=W_4$ by at least $W_8+x$, so $2W_2=W_4$ is necessary. It gives $W_5=W_2+W_3\in b_2+S$, contradicting minimality of $b_5$.

This excludes all possible zero orbits for $p=1,4,7$ and completes the proof.
\end{proof}

\begin{theorem}\label{symmetric-multiplicity-nine}
Let $S$ be a symmetric numerical semigroup with $\operatorname{m}(S)=9$. Then every two-generated relative ideal of $S$ is Huneke--Wiegand.
\end{theorem}

\begin{proof} 
Suppose that $I$ is a two-generated relative ideal that is not Huneke--Wiegand. By Lemma~\ref{translationHW}, after translating $I$ we may write $I=\{0,x\}+S$ with $x\in\mathbb N\setminus S$. Lemma~\ref{threshold-consequences-nine} gives the generator configuration required by Proposition~\ref{shift-reduction-nine}. Since $I$ is not Huneke--Wiegand, Theorem~\ref{effective-characterization}
gives $\beta_k=\gamma_k$ for every $k$.
Lemma~\ref{threshold-consequences-nine} then yields
$\min_i|\Delta_i|=0$, so $\Delta_i=0$ for some $i$. Proposition~\ref{shift-reduction-nine} then gives $\beta_k>\gamma_k$ for some $k$, a contradiction. 
\end{proof}

\begin{corollary}\label{symmetric-multiplicity-at-most-nine}
Every symmetric numerical semigroup of multiplicity at most nine is
Huneke--Wiegand.
\end{corollary}

\begin{proof}
By Proposition~\ref{known-multiplicity-bound}, it suffices to
consider a symmetric numerical semigroup $S$ of multiplicity nine.
Suppose that $I$ is a relative ideal of $S$ that is not
Huneke--Wiegand. Then
\[
\mu_S(I+I^*)=\mu_S(I)\mu_S(I^*),
\]
since strict inequality would imply that $I$ is Huneke--Wiegand.
By \cite[Final Notes, p.~4689]{H-1999}, the pair
$(\mu_S(I),\mu_S(I^*))$ must therefore be either $(2,3)$
or $(3,2)$.

In the first case, Theorem~\ref{symmetric-multiplicity-nine}
applies to $I$, and in the second, it applies to $I^*$.
Since $S$ is symmetric, $I^{**}=I$. Hence, by
\cite[Theorem~6]{GL} and the symmetry of the tensor product,
$I$ is Huneke--Wiegand if and only if $I^*$ is.
Thus, in either case, we obtain a contradiction.
\end{proof}

\section*{Acknowledgements}

The first and third authors are partially supported by grant PID2022-138906NB-C21, and the second author is supported by grant PID2022-137283NB-C22. Both grants are funded by MICIU/AEI/10.13039/501100011033 and by the ERDF (“A way of making Europe”). The first author also receives support from the Spanish Ministry of Science and Innovation (MICINN) through the Severo Ochoa and María de Maeztu Programme for Centres and Units of Excellence (CEX2020-001105-M). The third author also receives support through grant GR24068, funded by the Junta de Extremadura and partially co-funded by the Fondo Europeo de Desarrollo Regional.

The authors would like to thank Micah Leamer for fruitful discussions during the preparation of earlier drafts of this manuscript.

%%%%%%%%%%%%%%%%%%%%%%%%%%%%%%%%%%%%%%%%%%%%%%%%%%%%%%%%%%%%%%%%%%%%%%
%%%%%%%%%%%%%%%%%%%%%%%%%%%%%%%%%%%%%%%%%%%%%%%%%%%%%%%%%%%%%%%%%%%%%%

\end{document}